\documentclass[11pt]{article}
\usepackage[utf8]{inputenc}
\usepackage[T1]{fontenc}
\usepackage[english]{babel}
\usepackage[a4paper,margin=1in]{geometry}
\usepackage{graphicx}
\usepackage{subfigure}
\usepackage{multirow}
\usepackage{amsfonts}
\usepackage{amsmath}
\usepackage{bm}
\usepackage{comment}
\usepackage{times}
\usepackage{algorithm}
\usepackage{algpseudocode}
\usepackage{setspace}
\usepackage{tcolorbox} 
\usepackage[normalem]{ulem} 
\usepackage{amssymb,amsthm} 
\usepackage{rotating} 
\usepackage{enumerate} 
\usepackage[dvips]{epsfig} 
\usepackage{multicol} 
\usepackage{url} 
\usepackage{color} 
\usepackage{xfrac} 
\usepackage{float}  
\usepackage{hyperref} 
\hypersetup{hidelinks}
\usepackage{orcidlink}
\usepackage{booktabs,caption}
\usepackage[section]{placeins}
\newtheorem{teo}{Theorem}
\newtheorem{prop}[teo]{Proposition}
\newcommand{\R}{\mathbb{R}}
\newcommand{\sech}{\operatorname{sech}}
\newcommand{\rP}{r_\Phi}

\usepackage{authblk}

\title{Why PINNs Misplace Viscous Burgers Shocks}
\author[1]{André J. P. de Oliveira\,\orcidlink{0000-0003-4566-5586}\thanks{Corresponding author: \texttt{andre.pereira@ifnmg.edu.br}}}
\affil[1]{Federal Institute of Northern Minas Gerais, IFNMG, Campus Porteirinha, Avenida José Silveira Lopes, nº 429 Vila Serranópolis, Porteirinha - MG, 39520-000, Brazil.}
\date{}

\begin{document}
\maketitle

\begin{abstract}
\noindent Physics-informed neural networks can reproduce the width of a viscous shock and misplace it. We investigate how the spatial concentration of the Burgers equation residual affects the information on shock position available at collocation points. We compare the strong residual with the residual of the potential equation, whose spatial derivative is the strong residual. For a displaced shock model, we prove that, at fixed sample size, the relative variance of the sampled energy of the strong residual grows as the inverse of the shock width, whereas that of the potential residual remains bounded. We also characterize the spectral distribution of the residuals and the dependence of their energies on width. At the higher viscosity, resampling reduces the median relative error of the direct parameterization from $14\%$ to $1.4\%$ over five paired seeds. At this viscosity, with fixed points and the potential parameterization held constant, replacing the strong loss with the potential loss reduces the median displacement by a factor of approximately $60$. Also with fixed points, the median global error with the potential loss stabilizes with fewer points, but the direct parameterization with the strong loss achieves higher accuracy on the two largest sets evaluated. At the lower viscosity, the advantage of the potential loss in global error persists after resampling.
\newline 

\noindent \textbf{Keywords:} collocation points, stochastic quadrature, importance sampling, potential formulation, negative norms, spectral analysis.
\end{abstract}

\newpage
\section*{Highlights}
\begin{itemize}
	\item Physics-informed neural networks can reproduce the width of a viscous Burgers shock and misplace it.
	\item For a displaced shock, the relative variance of the sampled strong residual energy grows as the inverse of the shock width, whereas that of the potential residual remains bounded.
	\item Resampling the collocation points reduces the shock displacement under the direct parameterization.
	\item With fixed points, the comparison between the strong and potential losses depends on the number of collocation points.
\end{itemize}

\newpage

\section{Introduction}
\setstretch{1.15}

The width and position of a viscous shock can be reproduced with very different levels of accuracy. For Burgers' equation, a benchmark problem for physics-informed neural networks (PINNs)~\cite{raissi2019}, minimizing the sampled strong loss, associated with the residual of the equation in differential form, can produce excessively wide or displaced shocks~\cite{otmani2026}.

In hyperbolic conservation laws, the propagation speed of a discontinuity is determined by the Rankine--Hugoniot condition~\cite{whitham1974}, and errors in this speed accumulate over time and alter the shock position. Nonconservative numerical schemes can indeed converge to incorrect solutions, with error concentrated at shocks~\cite{hou1994}. For PINNs, Otmani and coauthors~\cite{otmani2026} showed that, for a viscous shock with the exact shape and variable width, the energy of the strong residual reaches a local maximum at three times the exact width and decreases for larger widths. In their experiments, the Huber loss produces narrower profiles without systematic improvement in position. Since this energy is concentrated in the shock layer, a fixed sample may contain few points in this region~\cite{otmani2026}. We investigate the hypothesis that this undersampling allows large position errors even when the sampled loss is small.

Strategies for resolving shocks with PINNs include local residual weighting combined with jump conditions and global conservation~\cite{liu2024}, adaptive artificial viscosity~\cite{coutinho2023} and concentration of collocation points near discontinuities~\cite{mao2020}. General collocation strategies include residual-based adaptive refinement~\cite{lu2021}, resampling and its adaptive variants~\cite{wu2023}, point retention and release~\cite{daw2023} and importance sampling~\cite{nabian2021}. The relationship between loss at training points and solution error involves the accuracy of residual quadrature~\cite{mishra2023}, and a network can reduce the residual at collocation points while keeping it large between them~\cite{andersen2026}. Sensitivity to point placement may also depend on the chosen residual formulation.

One alternative is to formulate the loss from integral balances or entropy inequalities. wPINNs~\cite{deryck2024} use a minimax formulation based on Kružkov's entropy inequalities in weak form, and Chaumet and Giesselmann~\cite{chaumet2024} reformulate the computation of the dual norm of the residual in this approach. Conservative PINNs~\cite{jagtap2020} enforce flux continuity at interfaces between subdomains. Patel and coauthors~\cite{patel2022} use balances over space--time control volumes, and Wang and Yang~\cite{wangyang2024} introduce an auxiliary network for integral potentials. Rajvanshi and Ketcheson~\cite{rajvanshi2024} report gains in shock position and speed with integral PINNs.

Another distinction between formulations concerns the norm in which the residual is measured. Kalchev and Manteuffel~\cite{kalchev2020} relate a finite element formulation for hyperbolic balance laws to least squares in negative norms. In the opposite direction, gradient-enhanced PINNs~\cite{yu2022} and Sobolev training~\cite{son2023} include derivatives of the residual in the loss.

Among formulations that integrate the residual, that of Xiong and Liu~\cite{xiong2026} is the starting point of this work. It recovers the solution by spatial differentiation of a potential and combines the squared losses of the potential and strong residuals, with different weights in compression regions. In two paired comparisons involving moving shocks of the inviscid Burgers equation, Xiong and Liu~\cite{xiong2026} observe that removing the potential loss increases the final position error, with little change in width in one case. These results motivate an examination of the effect of spatial integration of the residual on the sensitivity of shock position to sampling.

The analysis and experiments provide three contributions. First, for a displaced shock model, we characterize the spatial and spectral distribution of the energy of both residuals and prove that, at fixed sample size, the relative variance of the estimate of this energy grows as the inverse of shock width for the strong residual and remains bounded for the potential residual (Section~\ref{sec:pos}). Second, we extend the width analysis of~\cite{otmani2026} to the potential formulation and a scale of Sobolev norms, and characterize the effect of width on the residual energies for a profile with fixed center (Section~\ref{sec:larg}). Third, we compare the strong and potential losses under the same parameterization and assess the effect of resampling at two viscosities. At the higher viscosity, we also examine dependence on the number of fixed points and the effects of restarting the optimizer, penalizing mass, the mean mode of the potential residual and enforcing symmetry (Section~\ref{sec:exp}).

The experiments show that, in the direct parameterization, resampling reduces shock displacement and brings the losses evaluated using training and independent quadratures closer together. In the potential parameterization, agreement between quadratures of the strong loss can coexist with large global error. At the higher viscosity, the comparison between direct parameterization with strong loss and potential parameterization with potential loss depends on the number of fixed points.

The rest of the paper is organized as follows. Section~\ref{sec:form} defines the parameterizations and losses and establishes the spectral relationship between the residuals. Section~\ref{sec:anal} analyzes the displacement models, sampling concentration and width laws. Section~\ref{sec:exp} presents the numerical protocol, sampling experiments and controls for mass, mean mode and symmetry. Sections~\ref{sec:disc} and~\ref{sec:concl} present the discussion and conclusions.

\section{Formulation}\label{sec:form}
\begin{figure}[!htb]\centering
\includegraphics{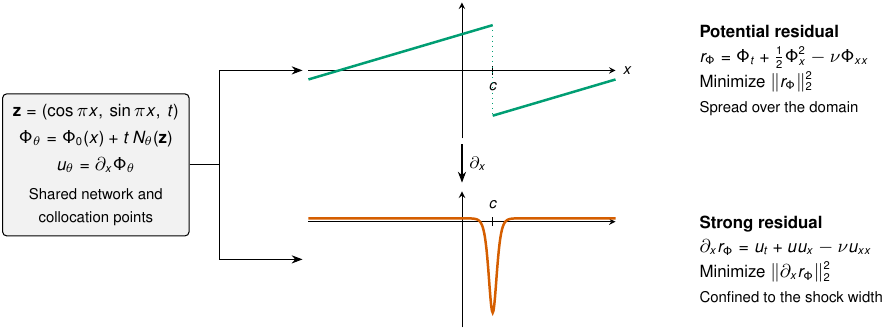}
\caption{Strong and potential losses under the same parameterization. The plots illustrate the residuals in Eq.~\eqref{eq:res} for the displaced layer model of Section~\ref{sec:pos}, where $c$ denotes the shock center.}\label{fig:rede}
\end{figure}

To compare the strong and potential losses under the same initial and periodicity conditions, we consider the viscous Burgers equation
\begin{equation}\label{eq:burgers}
u_t+u\,u_x=\nu\,u_{xx},\qquad u(x,0)=u_0(x),\qquad x\in[-1,1]\ \text{periodic},\ t\in[0,T],
\end{equation}
with $\nu,T>0$, $u_0$ smooth, periodic and of zero mean, $L=2$ the domain length and $Q=[-1,1]\times(0,T)$. In the direct parameterization, the network represents the correction to $u_0$. In the potential parameterization, it represents the correction to a primitive $\Phi_0$ of $u_0$. The potential equation is the one linearized by the Cole--Hopf transformation~\cite{hopf1950,cole1951}. With $N_\theta$ denoting the network with parameters $\theta$, we write, in the latter case,
\begin{equation}\label{eq:ansatz}
\Phi_\theta(x,t)=\Phi_0(x)+t\,N_\theta(\cos\pi x,\sin\pi x,t),\qquad u_\theta=\partial_x\Phi_\theta .
\end{equation}
The initial condition and periodicity hold exactly, and $\int u_\theta\,dx=0$ for every $t$ and every $\theta$. Mass is conserved by construction. For a potential $\Phi$ and $u=\partial_x\Phi$, we define
\begin{equation}\label{eq:res}
\rP=\partial_t\Phi+\tfrac12(\partial_x\Phi)^2-\nu\,\partial_{xx}\Phi,\qquad
R_{\rm f}(u)=u_t+u\,u_x-\nu\,u_{xx}=\partial_x\rP .
\end{equation}
For $\Phi=\Phi_\theta$, the two losses compared are the averages over $Q$ of $\rP^2$ (\emph{potential}) and $(\partial_x\rP)^2$ (\emph{strong}), estimated during training on the same points (Figure~\ref{fig:rede}). The strong loss uses the same differential operator in both parameterizations. The potential residual involves spatial derivatives of $\Phi_\theta$ up to second order, and the strong residual up to third order.

To identify the spectral weighting of each loss, on the torus $\mathbb T_L$ we adopt $\xi_k=2\pi k/L$, $\widehat h_k=L^{-1}\int_0^Lh(x)e^{-i\xi_kx}\,dx$ and $\|h\|_{\dot H^s}^2=L\sum_{k\ne0}|\xi_k|^{2s}|\widehat h_k|^2$. Since $\widehat{(\partial_xh)}_k=i\xi_k\widehat h_k$, Parseval's identity gives
\begin{equation}\label{eq:calibre}
\|\rP\|_2^2=\|\partial_x\rP\|_{\dot H^{-1}}^2+L\,|\overline{\rP}|^2,
\end{equation}
for each $t$, with $\overline{\rP}(t)$ denoting the spatial mean. The potential loss measures the strong residual in $\dot H^{-1}$ and penalizes the mean mode of $\rP$. The gauge transformation $\Phi\mapsto\Phi+C(t)$, with $C(0)=0$, adds $C'(t)$ to $\rP$ and preserves $\partial_x\rP$.

\section{Analysis}\label{sec:anal}
We analyze separately the effects of displacing the shock and changing its width on the energy of the residuals.

\subsection{Position}\label{sec:pos}

We distinguish the displacement produced by translating the entire solution from that produced by misplacing a stationary layer between prescribed outer states. At each time, we define the spatial energies of the residuals,
\begin{equation}\label{eq:energias}
E_{\rm f}=\int_D|\partial_x\rP|^2\,dx,\qquad E_\Phi=\int_D|\rP|^2\,dx,
\end{equation}
with $D=\mathbb T_L$ in this section and $D=\R$ in Section~\ref{sec:larg}.

Let $b\in C^1([0,T])$, with $b(0)=0$, and let $\Phi$ be the potential of the exact solution in the zero-residual gauge. For the translation $\Phi_b(x,t)=\Phi(x-b(t),t)$, the chain rule gives $\rP=-b'(t)\,u(x-b(t),t)$ and $\partial_x\rP=-b'(t)\,u_x(x-b(t),t)$, and therefore
\begin{equation}\label{eq:pos}
E_{\rm f}=b'^2\,\|u_x\|_2^2,\qquad E_\Phi=b'^2\,\|u\|_2^2 .
\end{equation}
By Eq.~\eqref{eq:pos}, the energies depend on the translation speed and vanish when $b'=0$.

A distinct mechanism occurs when the center of the layer shifts relative to the prescribed outer states. We prescribe the residual of a stationary shock of width $a>0$ and center $c$, with outer states $u_-(c)$ and $u_+(c)$, jump $\Delta=u_--u_+>0$ and mean $\sigma=(u_-+u_+)/2$. For a stationary profile on the real line connecting these states whose derivative vanishes at infinity, the integral of the strong residual is $[u^2/2-\nu u_x]_{-\infty}^{+\infty}=(u_+^2-u_-^2)/2=-\sigma\Delta$, and the corresponding Rankine--Hugoniot speed is $\sigma$. If $u_\pm$ are of class $C^2$ near the origin, with $u_-(0)+u_+(0)=0$ and $u_-'(0)=u_+'(0)=s$, then $\sigma=s\,c+O(c^2)$ as $c\to0$. We model the localized contribution by a kernel of unit mass, with the uniform compensation that ensures the zero mean required by periodicity of the primitive,
\begin{equation}\label{eq:modelo}
\partial_x\rP=\sigma\Delta\Big(\frac1L-K_a(x-c)\Big),\qquad K_a(x)=\sum_{j\in\mathbb Z}\frac1{2a}\sech^2\Big(\frac{x+jL}{a}\Big),
\end{equation}
and take $\rP$ to be the zero-mean periodic primitive. For fixed $L$, $c$ and $\sigma\Delta\ne0$, as $a\downarrow0$,
\begin{equation}\label{eq:pos2}
E_{\rm f}\sim\frac{\sigma^2\Delta^2}{3a},\qquad E_\Phi\sim\frac{\sigma^2\Delta^2L}{12}.
\end{equation}
Indeed, the cross contributions between the periodized copies of the kernel are exponentially small, so that $\|K_a\|_2^2\sim(4a)^{-1}\int_{\R}\sech^4z\,dz=1/(3a)$, and $\|L^{-1}-K_a\|_2^2=\|K_a\|_2^2-L^{-1}$. Let $S(y)=y/L-1/2$ on $(0,L)$, extended periodically. Since $S'=L^{-1}-\delta_0$ in the sense of distributions, $\rP=\sigma\Delta\,(S*K_a)(\cdot-c)$, where $(S*K_a)(x)=\int_0^LS(x-y)K_a(y)\,dy$. The family $K_a$ is an approximate identity, hence $S*K_a\to S$ in $L^2(\mathbb T_L)$, and $\|S\|_2^2=L/12$. Thus, the energy ratio grows as $E_{\rm f}/E_\Phi\sim4/(La)$ in the thin-shock limit.

Concentration of the energy of the strong residual makes the probability of sampling the region contributing most to the integral relevant. We quantify this effect for the model in Eq.~\eqref{eq:modelo} using the classical identity for the variance of importance sampling estimators~\cite{owen2013}.

\begin{prop}[sampling concentration]\label{prop:amostra}
Consider the model in Eq.~\eqref{eq:modelo}, with fixed $L$, $c$ and $\sigma\Delta\ne0$. Let $X_1,\ldots,X_N$ be independent and identically distributed on $\mathbb T_L$, with density $p$ independent of $a$, continuous at $c$ and such that $0<p_{\min}\le p\le p_{\max}<\infty$. For $R\in\{\partial_x\rP,\rP\}$, let $E=\int_{\mathbb T_L}R^2\,dx$ and $\widehat E=N^{-1}\sum_{i=1}^NR(X_i)^2/p(X_i)$. As $a\downarrow0$,
\begin{equation}\label{eq:var}
\frac{\operatorname{Var}\widehat E_{\rm f}}{E_{\rm f}^2}\sim\frac{18}{35\,N\,a\,p(c)},\qquad
\frac{\operatorname{Var}\widehat E_\Phi}{E_\Phi^2}=O\Big(\frac1N\Big)\ \text{uniformly in }a.
\end{equation}
For fixed $N$, the localized component $\widehat E_{\rm loc}=(\sigma\Delta)^2N^{-1}\sum_{i}K_a(X_i-c)^2/p(X_i)$ converges to zero in probability as $a\to0$, although $\mathbb E\,\widehat E_{\rm loc}\sim(\sigma\Delta)^2/(3a)$. For the potential residual, if there exist $K>0$, $\gamma\in(0,1]$ and a measurable set $A$, independent of the sample, with $\mathbb P(X_1\in A)\ge\gamma$ and $|\rP|\ge K|c|$ on $A$, then $\widehat E_\Phi\ge C\gamma K^2c^2$ with probability at least $1-e^{-N\gamma/8}$ and $C=1/(2p_{\max})$.
\end{prop}
\begin{proof}
For $Y=R(X_1)^2/p(X_1)$, we have $\mathbb E\,Y=E$ and $\mathbb E\,Y^2=\int_{\mathbb T_L}R^4/p\,dx$. By independence, $\operatorname{Var}(\widehat E)/E^2=N^{-1}\big(E^{-2}\int_{\mathbb T_L}R^4/p\,dx-1\big)$. By continuity of $p$ at $c$, the change of variables $x=c+az$ and dominated convergence, $\int_{\mathbb T_L}K_a(x-c)^4/p(x)\,dx\sim(16a^3p(c))^{-1}\int_{\R}\sech^8z\,dz=2/(35\,a^3p(c))$, and the terms containing the uniform compensation are $O(a^{-2})$. Since $E_{\rm f}^2\sim(\sigma\Delta)^4/(9a^2)$, the first estimate follows. For the potential, $\|S*K_a\|_\infty\le\|S\|_\infty=1/2$ gives $\int_{\mathbb T_L}\rP^4/p\,dx\le(\sigma\Delta)^2E_\Phi/(4p_{\min})$, and the second estimate follows from Eq.~\eqref{eq:pos2}, uniformly for small $a$. The probability that some point lies at a periodic distance from $c$ less than $ba$ is bounded by $2bNa\,p_{\max}$, and outside this strip $K_a(X_i-c)^2\le Ca^{-2}e^{-4b}$. With $b=\log(L/a)$ and $p\ge p_{\min}$, it follows that $\widehat E_{\rm loc}\to0$ in probability. Finally, if $Z$ counts the points in $A$, then $Z$ is binomial with parameters $N$ and $\gamma_A=\mathbb P(X_1\in A)\ge\gamma$, and $\mathbb P(Z<N\gamma/2)\le e^{-N\gamma/8}$ by the Chernoff bound. On the complementary event, $\widehat E_\Phi\ge ZK^2c^2/(Np_{\max})\ge\gamma K^2c^2/(2p_{\max})$.
\end{proof}

By Eq.~\eqref{eq:var}, for a prescribed profile, the scale $Na\,p(c)$ governs the relative variance of the sampled energy of the strong residual in the thin-shock limit.

Spatial concentration of the strong residual is also reflected in the distribution of its energy among Fourier modes. As $a\downarrow0$, $\partial_x\rP\to\sigma\Delta\,(L^{-1}-\delta_c)$ in the sense of distributions and $\rP\to\sigma\Delta\,S(\cdot-c)$ in $L^2(\mathbb T_L)$ (Figure~\ref{fig:teoria}a). The Fourier transform of $\sech^2$ gives $\widehat K_{a,k}=L^{-1}q(a\xi_k)$, with $q(z)=(\pi z/2)/\sinh(\pi z/2)$ and $q(0)=1$. For $k\ne0$, $\widehat{(\partial_x\rP)}_k=-(\sigma\Delta/L)\,e^{-i\xi_kc}\,q(a\xi_k)$ and $\widehat{(\rP)}_k=\widehat{(\partial_x\rP)}_k/(i\xi_k)$. Thus, for $1\le|k|\le C L/a$, with fixed $C>0$, the magnitudes are comparable to $|\sigma|\Delta/L$ and $|\sigma|\Delta/|k|$, respectively. By Parseval's identity, Eq.~\eqref{eq:pos2} and $\sum_{k>K}k^{-2}=O(K^{-1})$, the modes $1\le|k|\le K$, with $1\ll K\ll L/a$, concentrate a fraction $O(Ka/L)$ of the energy of the strong residual and $1-O(1/K)$ of that of the potential residual. In the potential residual, position error appears as a low-mode signal with broad support. In the strong residual, it appears as a broadband signal whose relative energy in the low modes vanishes in the thin-shock limit.

\subsection{Width}\label{sec:larg}

To isolate the effect of width, we fix the shock center and vary the spatial scale of a stationary profile on the real line. We adopt $\widehat h(\xi)=\int_{\R}h(x)e^{-i\xi x}\,dx$ and $\|h\|_{\dot H^s}^2=(2\pi)^{-1}\int_{\R}|\xi|^{2s}|\widehat h(\xi)|^2\,d\xi$.

\begin{teo}[width laws]\label{teo:larg}
Let $\nu,\Delta,\ell>0$ and let $a=4\nu/\Delta$ be the exact shock width. Consider the stationary profile and its potential,
\begin{equation}\label{eq:perfil}
u_\ell(x)=-\frac\Delta2\tanh\frac x\ell,\qquad \Phi_\ell(x,t)=-\frac{\Delta\ell}2\log\cosh\frac x\ell-\frac{\Delta^2}8\,t .
\end{equation}
Then the spatial energies of the residuals are
\begin{equation}\label{eq:larg}
E_{\rm f}(\ell)=\int(\partial_x\rP)^2dx=\frac{\Delta^4}{60\,\ell}\Big(1-\frac a\ell\Big)^{2},\qquad
E_{\Phi}(\ell)=\int\rP^2dx=\frac{\Delta^4\,\ell}{48}\Big(1-\frac a\ell\Big)^{2}.
\end{equation}
On $\ell\ge a$, $E_{\rm f}$ has a local maximum at $\ell=3a$ and tends to zero as $\ell\to\infty$, and $E_\Phi$ is increasing. More generally, for $s>-1/2$,
\[
\|\rP\|_{\dot H^s}^2=\frac{C_s\Delta^4}{64}\,(\ell-a)^2\,\ell^{-1-2s},\qquad C_s=\frac1{2\pi}\int|\xi|^{2s}\,\big|\widehat{\sech^2}(\xi)\big|^2d\xi .
\]
For $\ell>a$, this energy is increasing if $s\le1/2$ and reaches its maximum at $\ell=a\,(2s+1)/(2s-1)$ if $s>1/2$.
\end{teo}
\begin{proof}
For the profile in Eq.~\eqref{eq:perfil}, with $z=x/\ell$, $\rP=-\frac{\Delta^2}8(1-\frac a\ell)\sech^2z$ and $\partial_x\rP=\frac{\Delta^2}{4\ell}(1-\frac a\ell)\tanh z\,\sech^2z$. The substitution $y=\tanh z$ gives $\int_{\R}\sech^4z\,dz=4/3$ and $\int_{\R}\tanh^2z\,\sech^4z\,dz=4/15$. Since $\widehat{\rP}(\xi)=-(\Delta^2/8)(\ell-a)\,\widehat{\sech^2}(\ell\xi)$, the change of variables $\zeta=\ell\xi$ yields the general formula, whose derivative with respect to $\ell$ has the sign of $(\ell-a)\,[(1-2s)\ell+(1+2s)a]$. Since $\sech^2$ belongs to the Schwartz class and its transform does not vanish at the origin, $C_s<\infty$ if and only if $s>-1/2$.
\end{proof}

\begin{figure}[!htb]\centering
\includegraphics{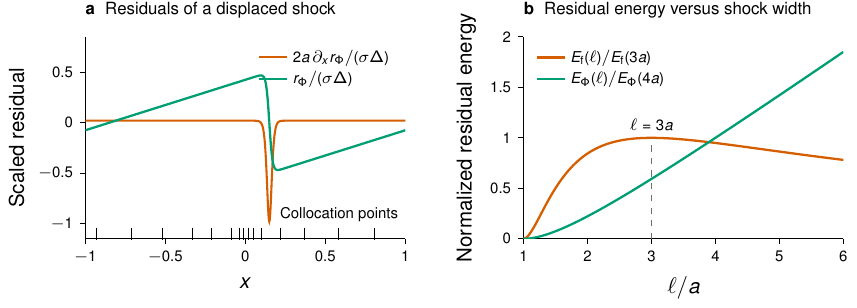}
\caption{(a) Residuals of the model in Eq.~\eqref{eq:modelo} for $L=2$, $a=0.02$ and $c=0.15$, at the indicated scales. Vertical marks illustrate collocation points. (b) Energies in Eq.~\eqref{eq:larg} for $\ell\ge a$, normalized by the local maximum of $E_{\rm f}$, indicated by the dashed line, and by the value of $E_\Phi$ at $\ell=4a$.}\label{fig:teoria}
\end{figure}

The expression for $E_{\rm f}$ recovers the result of~\cite{otmani2026}. For profiles wider than the exact one, $E_\Phi$ increases monotonically with width (Figure~\ref{fig:teoria}b). By the identity $\|\partial_x\rP\|_{\dot H^{s-1}}=\|\rP\|_{\dot H^s}$, the energy of the strong residual in $\dot H^r$, with $r>-3/2$, exhibits a maximum followed by decay to zero precisely when $r>-1/2$.

\section{Experiments}\label{sec:exp}
In trained networks, the experiments examine the sensitivity to sampling indicated by the analysis.

\subsection{Test problems and numerical protocol}

We consider Eq.~\eqref{eq:burgers} with
\begin{equation}\label{eq:teste}
u_0(x)=-\sin\pi x,\qquad T=1,\qquad \nu\in\Big\{\frac{0.01}{\pi},\ 5\times10^{-4}\Big\},
\end{equation}
and $\Phi_0(x)=\cos(\pi x)/\pi$ in Eq.~\eqref{eq:ansatz}. The solution with the data in Eq.~\eqref{eq:teste} is odd and develops a stationary shock at the origin. At the higher viscosity, the jump at the final time is $\Delta\approx1.47$, and the width is $a=4\nu/\Delta\approx9\times10^{-3}$.

\paragraph{Discretization and training.} The network has four hidden layers of 32 neurons, hyperbolic tangent activation and double precision. Collocation times are uniform on $(0,T]$. Half the positions are uniform on $[-1,1]$, and the other half follow a Gaussian distribution with zero mean and standard deviation $0.05$, truncated to the domain. Let $\varphi_{0.05}$ be the density of this truncated Gaussian. For the $N$ collocation points $(x_i,t_i)$, the spatial density and weights are
\begin{equation}\label{eq:pesos}
p(x)=\tfrac14+\tfrac12\varphi_{0.05}(x),\qquad \omega_i=\frac{N/p(x_i)}{\sum_{j=1}^N1/p(x_j)} .
\end{equation}
Experimental sampling is stratified and uses normalized weights, whereas Proposition~\ref{prop:amostra} considers independent observations and unnormalized weights. The points remain fixed except in the resampling trials. Training uses Adam with initial learning rate $2\times10^{-3}$ and exponential decay to one tenth of this value, followed by L-BFGS with a line search satisfying the strong Wolfe conditions and a memory of 50 pairs. Initialization and collocation seeds are paired across methods. The budgets are
\begin{equation}\label{eq:orc}
(N,\,N_{\rm Adam},\,N_{\rm LBFGS},\,n_{\rm seeds})=
\begin{cases}
(512,\,3000,\,600,\,13),&\nu=0.01/\pi,\\
(2048,\,2000,\,600,\,5),&\nu=5\times10^{-4}.
\end{cases}
\end{equation}

\paragraph{Metrics.} The reference $u_{\rm ref}$ is computed by a Fourier pseudospectral method with fourth-order exponential integration, 4096 modes and 4000 steps at the higher viscosity and 16384 modes and 20000 steps at the lower viscosity. The relative difference from the solution computed at half the resolution is below $3\times10^{-10}$ in both cases. We measure the relative space--time error, the final shock displacement and an estimate of its relative width given by the ratio of the maximum slopes of the profiles,
\begin{equation}\label{eq:metricas}
E_u=\frac{\|u_\theta-u_{\rm ref}\|_{L^2(Q)}}{\|u_{\rm ref}\|_{L^2(Q)}},\quad
d_{\rm s}=\min_{|x|\le0.6}\big\{|x|:\,u_\theta(x,T)=0\big\},\quad
w_{\rm s}=\frac{|\partial_xu_{\rm ref}(0,T)|}{\max_x\,[-\partial_xu_\theta(x,T)]}.
\end{equation}
We locate the zeros by linear interpolation on 2401 equidistant points and report the medians of the individual metrics. We denote the final loss at the training points by $\mathcal J_{\rm tr}$ and the same loss evaluated by independent quadrature by $\mathcal J_{\rm ind}$, using the midpoint rule with 1024 cells in $|x|\le0.3$, 512 in the rest of the domain and 16 time instants. For each run, we define the ratio between the two and the mean spectral power of the strong residual,
\begin{equation}\label{eq:gamma}
\Gamma=\frac{\mathcal J_{\rm ind}}{\mathcal J_{\rm tr}},\qquad
P_k=\frac18\sum_{j=1}^{8}\big|\widehat{R_{\rm f}(u_\theta)}_k(t_j)\big|^2,\qquad t_j=\frac{(2j-1)\,T}{16},
\end{equation}
with the Fourier coefficients computed on a uniform grid of 2048 points.

\paragraph{Methods.} With the weights in Eq.~\eqref{eq:pesos}, the sample loss with integrand $H$ is
\begin{equation}\label{eq:perda}
\mathcal J_N(H)=\frac1N\sum_{i=1}^N\omega_i\,H(x_i,t_i) .
\end{equation}
With $G=(-\partial_xu_\theta)_+$, we compare the following methods, specified by parameterization and integrand:
\begin{description}\setlength{\itemsep}{0pt}
\item[(a) Strong:] direct ansatz $u_\theta=u_0+t\,N_\theta(\cos\pi x,\sin\pi x,t)$ and integrand $H=R_{\rm f}(u_\theta)^2$.
\item[(b) Strong with mass:] (a) plus the penalty $10\,\langle(\int u_\theta\,dx)^2\rangle_t$, with the integral computed by the midpoint rule and the average taken over $t\in\{T/4,T/2,3T/4,T\}$.
\item[(c) Strong via potential:] ansatz in Eq.~\eqref{eq:ansatz} and integrand $H=(\partial_x\rP)^2$. Periodicity of the potential enforces zero mass at all times, a strategy related to exact enforcement of conservation laws through divergence-free fields~\cite{richter2022}.
\item[(d) Potential:] ansatz in Eq.~\eqref{eq:ansatz} and integrand $H=\rP^2$.
\item[(e) Mixture:] ansatz in Eq.~\eqref{eq:ansatz} and integrand $H=\big(\rP/(1+0.1\,G)\big)^2+0.1\,\big(\partial_x\rP/(1+G)\big)^2$, a viscous adaptation inspired by~\cite{xiong2026}. The denominators participate in differentiation.
\end{description}
The comparison that isolates the residual is (c) versus (d).

\paragraph{Sampling controls.} At the higher viscosity, crossing three initializations with three collocation samples yields nine runs per method and sampling strategy. The comparison between the two viscosities uses five paired seeds. Points are refreshed every 100 Adam iterations and every block of 50 L-BFGS iterations, with memory reset at each block. An additional control evaluates the effect of these resets with fixed points in methods (a) and (c) at the higher viscosity. Also at this viscosity, a sweep with $N=2^7,\ldots,2^{12}$ fixed points, five paired seeds, the same number of iterations and methods (a) and (d) measures dependence on the number of points. For the seed with median error in method (a) with fixed points, we evaluate $u_\theta$ and $R_{\rm f}(u_\theta)$ on a uniform grid with spacing $2/4096$ in $|x|\le0.25$ and at 100 time instants.

\paragraph{Mean mode and symmetry.} By Eq.~\eqref{eq:calibre}, the potential loss differs from the strong loss in spectral weighting and the presence of the mean mode. To separate the two effects, we use five paired seeds and a sample with $N_t=32$ times and 32 positions per time. Let $\langle h\rangle_i$ be the weighted mean of $h$ at time $t_i$, and let $m_i=\langle\rP\rangle_i$ and $\langle h\rangle=N_t^{-1}\sum_i\langle h\rangle_i$. With the ansatz in Eq.~\eqref{eq:ansatz}, we compare the functionals
\begin{equation}\label{eq:fatorial}
\langle(\partial_x\rP)^2\rangle,\qquad
\langle(\partial_x\rP)^2\rangle+\frac1{N_t}\sum_im_i^2,\qquad
\langle(\rP-m_i)^2\rangle,\qquad
\langle\rP^2\rangle .
\end{equation}
Over eight paired seeds, we enforce odd symmetry of $u_\theta$ by taking the odd part of $N_\theta$ in $x$ in the direct parameterization and the even part in the potential parameterization.

\subsection{Results with fixed points}
Methods (c) and (d) allow comparison of shock location under the same potential parameterization.

\begin{figure}[!htb]\centering
\includegraphics{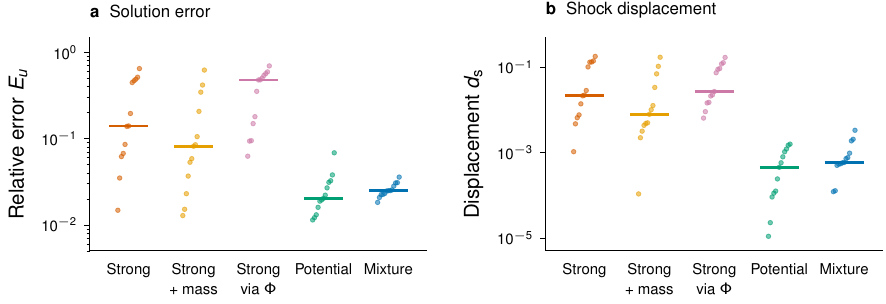}
\caption{Burgers' equation with $\nu=0.01/\pi$ and fixed collocation points. (a) Relative space--time error $E_u$. (b) Final shock displacement $d_{\rm s}$. Points represent 13 paired seeds, and horizontal segments represent medians.}\label{fig:res}
\end{figure}

\begin{table}[!htb]\centering\small
\caption{Burgers' equation, $\nu=0.01/\pi$, fixed points and 13 paired seeds: medians of $E_u$, $d_{\rm s}$ and $w_{\rm s}$, Eq.~\eqref{eq:metricas}, and maximum of $E_u$ across seeds.}\label{tab:main}
\begin{tabular}{llllll}
\toprule
& Ansatz & $E_u$ & $\max E_u$ & $d_{\rm s}$ & $w_{\rm s}$\\
\midrule
(a) Strong & $u$ & $14.1\%$ & $65\%$ & $2.2\times10^{-2}$ & $1.00$\\
(b) Strong with mass & $u$ & $8.2\%$ & $62\%$ & $7.9\times10^{-3}$ & $1.01$\\
(c) Strong via potential & $\partial_x\Phi$ & $48\%$ & $70\%$ & $2.7\times10^{-2}$ & $1.09$\\
(d) Potential & $\partial_x\Phi$ & $\mathbf{2.0\%}$ & $6.9\%$ & $\mathbf{4.5\times10^{-4}}$ & $1.02$\\
(e) Mixture & $\partial_x\Phi$ & $2.5\%$ & $3.6\%$ & $5.9\times10^{-4}$ & $1.20$\\
\bottomrule
\end{tabular}
\end{table}

Across the 13 paired seeds with fixed points, switching from (c) to (d) reduces the median error from $48\%$ to $2.0\%$ and the median displacement by a factor of approximately $60$ (Figure~\ref{fig:res} and Table~\ref{tab:main}). Median relative widths range from $1.00$ to $1.20$. Method (c) conserves mass exactly and has the largest median error. Method (b) reduces the median displacement of (a), with an error of $62\%$ for the worst seed.

With a thinner shock, $\nu=5\times10^{-4}$, the median errors for (a) through (e) are $27\%$, $12\%$, $29\%$, $6.2\%$ and $6.0\%$, and the displacements for (a), (c) and (d) are $2.8\times10^{-2}$, $2.2\times10^{-2}$ and $3.8\times10^{-3}$. The lowest medians remain those of (d) and (e), and the reduction in displacement between (c) and (d) is about sixfold. The medians of $w_{\rm s}$ are $1.07$ in (a), $1.12$ in (d) and approximately $6$ in (c) and (e).

\subsection{Sensitivity to collocation points}\label{sec:mec}
The spread of errors across seeds motivates examining separately the effects of network initialization, collocation point distribution and sample size.

Crossing initializations and samples separates the effect of the points from that of the initial weights. With fixed points, the error of method (a) ranges from $0.9\%$ to $3.5\%$ for one set of points and from $24\%$ to $47\%$ for another, with the same three initializations. Table~\ref{tab:ctrl} collects the medians of the nine combinations of initialization and collocation for methods (a), (c) and (d), with fixed and resampled points. The reduction in displacement is most pronounced in (a). In (c), the median of $\Gamma$ approaches unity and the error remains large.

To investigate the undersampling hypothesis, we compare the loss at the training points with its independent quadrature estimate. In the nine runs with fixed points, the medians of $\mathcal J_{\rm tr}$ and $\mathcal J_{\rm ind}$ are, respectively, $9.0\times10^{-5}$ and $4.5\times10^{-2}$ in (a) and $6.4\times10^{-6}$ and $1.5\times10^{-5}$ in (d). The medians of the individual ratios $\Gamma$ are $460$ and $2.4$.

\begin{table}[!htb]\centering\small
\caption{Effect of resampling for $\nu=0.01/\pi$: medians of $E_u$, $d_{\rm s}$ and the individual ratios $\Gamma$ across the nine combinations of three initializations and three collocation samples. The ratio $\Gamma$ refers to the strong loss in (a) and (c) and the potential loss in (d).}\label{tab:ctrl}
\begin{tabular}{llccc}
\toprule
Points & Method & $E_u$ & $d_{\rm s}$ & $\Gamma$\\
\midrule
Fixed & (a) Strong & $14\%$ & $2.1\times10^{-2}$ & $460$\\
& (c) Strong via potential & $35\%$ & $2.9\times10^{-2}$ & $81$\\
& (d) Potential & $1.9\%$ & $4.5\times10^{-4}$ & $2.4$\\
\midrule
Resampled & (a) Strong & $\mathbf{1.5\%}$ & $1.3\times10^{-3}$ & $1.0$\\
& (c) Strong via potential & $15\%$ & $1.5\times10^{-2}$ & $1.0$\\
& (d) Potential & $2.3\%$ & $5.8\times10^{-4}$ & $0.9$\\
\bottomrule
\end{tabular}
\end{table}

\begin{figure}[!htb]\centering
\includegraphics[width=\textwidth]{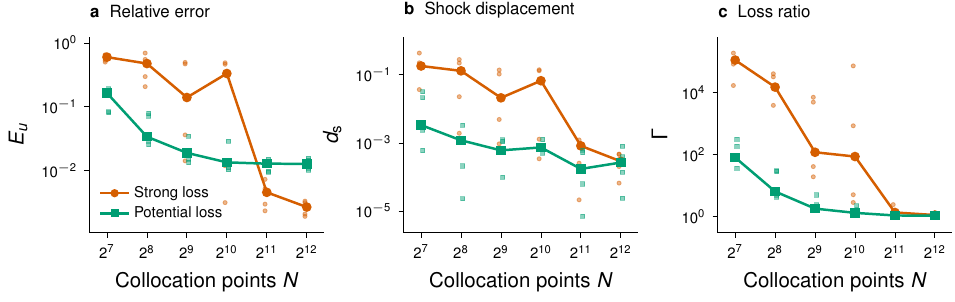}
\caption{Effect of the number of fixed points $N=2^j$, $j=7,\ldots,12$, for $\nu=0.01/\pi$, in method (a), with direct parameterization and strong loss, and method (d), with potential parameterization and potential loss. (a) Relative error $E_u$. (b) Final displacement $d_{\rm s}$. (c) Ratio $\Gamma$ of losses on the independent and training quadratures. Points represent five paired seeds, and lines connect the medians.}\label{fig:pontos}
\end{figure}

In addition to point distribution, we examine the effect of sample size on global error, shock displacement and agreement between quadratures. In the sweep in Figure~\ref{fig:pontos}, the median error of (a) varies nonmonotonically. For $N=2^7,2^8,2^9$ and $2^{10}$, the medians are $60\%$, $48\%$, $14\%$ and $33\%$, respectively, and in the last two cases the individual errors are below $4\%$ or above $10\%$. For $N=2^{11}$ and $2^{12}$, all errors are below $1\%$, with medians of $0.46\%$ and $0.27\%$. Between the endpoints of the sweep, the median of $\Gamma$ goes from $1.1\times10^5$ to $1.1$. In (d), the median error goes from $16\%$ to $3.4\%$ between $N=2^7$ and $2^8$ and remains between $1.3\%$ and $1.9\%$ from $2^9$ to $2^{12}$ points. Method (a) has lower median global error for $N=2^{11}$ and $2^{12}$, whereas the median displacement of (d) remains below that of (a) up to $N=2^{11}$. With $2^{12}$ points, both median displacements are close to $3\times10^{-4}$.

\subsection{Resampling at both viscosities}\label{sec:ream}
We next extend the comparison between fixed and resampled points to all five methods and both viscosities.

\begin{figure}[!htb]\centering
\includegraphics{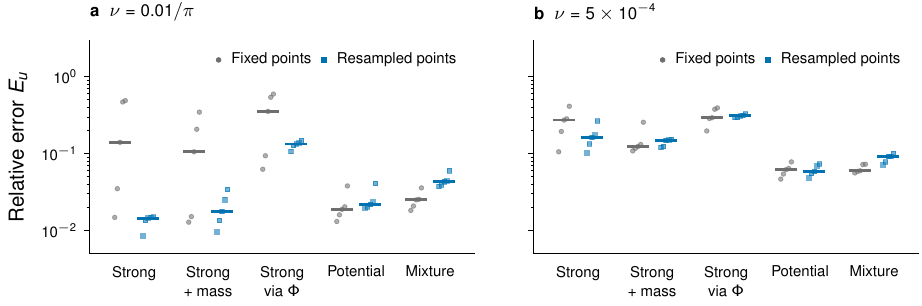}
\caption{Relative error $E_u$ of methods (a)--(e) for (a) $\nu=0.01/\pi$ and (b) $\nu=5\times10^{-4}$. Circles and squares represent fixed and resampled collocation points, respectively, over five paired seeds. Horizontal segments indicate medians.}\label{fig:ream}
\end{figure}

\begin{figure}[!htb]\centering
\includegraphics{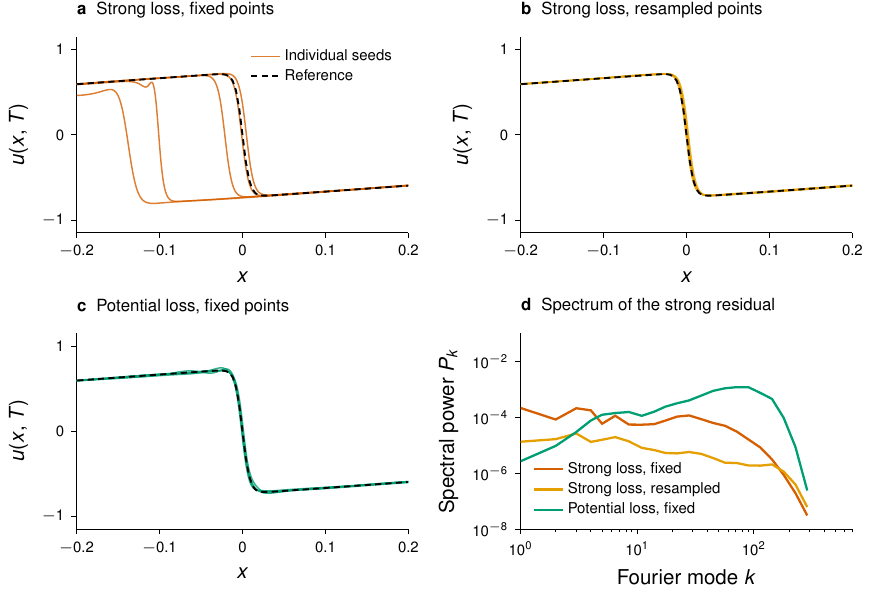}
\caption{Burgers' equation with $\nu=0.01/\pi$. (a)--(c) Final profile $u(x,T)$ near the shock in method (a) with fixed points, method (a) with resampled points and method (d) with fixed points. Colored curves represent five paired seeds, and the dashed curve represents the reference. (d) Median across seeds of the spectral power $P_k$, Eq.~\eqref{eq:gamma}, of the strong residual in the three configurations, identified by the same colors.}\label{fig:perfis}
\end{figure}

At the higher viscosity, with five paired seeds (Figure~\ref{fig:ream}a), resampling reduces the median error of (a) from $14\%$ to $1.4\%$ and the median displacement from $2.1\times10^{-2}$ to $1.1\times10^{-3}$. The median of $\Gamma$, Eq.~\eqref{eq:gamma}, goes from $113$ to $1.0$. In (d), the median error goes from $1.9\%$ to $2.2\%$. With fixed points, periodically resetting the L-BFGS memory raises the median error of (a) from $14\%$ to $18\%$ and changes that of (c) by about two percentage points. Figure~\ref{fig:perfis} compares the final profiles near the shock and the spectral distribution of the strong residual in the trained approximations.

\begin{figure}[!htb]\centering
\includegraphics[width=\textwidth]{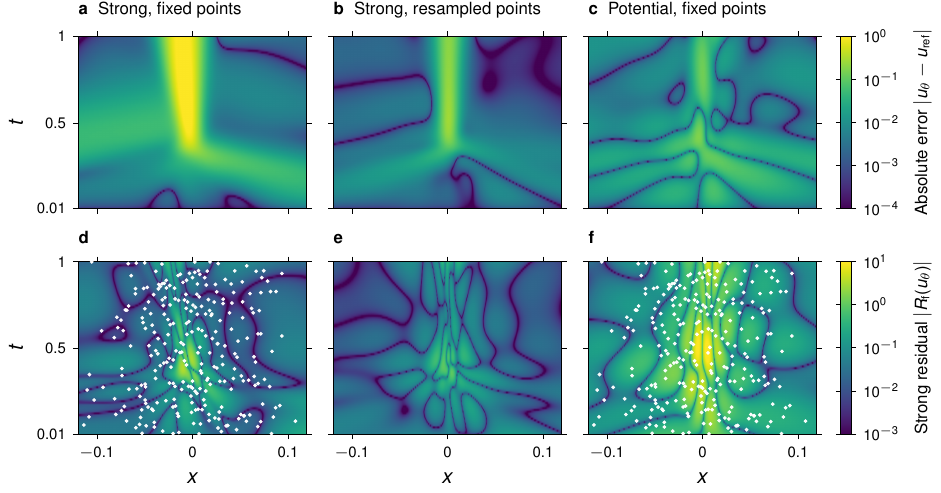}
\caption{Burgers' equation with $\nu=0.01/\pi$, one seed, in $|x|\le0.12$. (a)--(c) Absolute space--time error in method (a) with fixed points, method (a) with resampled points and method (d) with fixed points. (d)--(f) Magnitude of the strong residual in the same runs. White dots in (d) and (f) are the fixed collocation points.}\label{fig:mapas}
\end{figure}

The evolution of error near the shock clarifies how the displacement observed at the higher viscosity develops. In the run in Figure~\ref{fig:mapas}, with fixed points, the zero of $u_\theta$ in method (a) moves away from the origin starting at $t\approx0.3$ and reaches $|x|=2.1\times10^{-2}$ at $t=T$, and the error concentrates in the strip between the origin and the displaced shock. With resampled points, and in method (d) with fixed points, the zero remains within $2.5\times10^{-3}$ of the origin for $t\ge0.3$. The maximum of $|R_{\rm f}(u_\theta)|$ on the grid is $3.5$ in (a) with fixed points, $1.0$ in (a) with resampled points and $12$ in (d) with fixed points.

At the lower viscosity (Figure~\ref{fig:ream}b), resampling reduces the median error of (a) from $27\%$ to $16\%$ and the displacement from $2.8\times10^{-2}$ to $1.1\times10^{-2}$, with the median of $\Gamma$ going from 11 to $0.9$. The median errors of (b), (c), (d) and (e) go from $12\%$, $29\%$, $6.2\%$ and $6.0\%$ to $15\%$, $31\%$, $5.8\%$ and $9.2\%$, respectively. With resampling, the median error of (a) is $2.8$ times that of (d). Under the equal-jump approximation, the budgets in Eq.~\eqref{eq:orc} give a ratio of approximately $0.63$ between the values of $Na$ at the lower and higher viscosities.

\subsection{Mass conservation, mean mode and symmetry}\label{sec:ctrl}
Finally, we examine the contribution of mass conservation, mean-mode penalization and symmetry to shock location.

\begin{figure}[!htb]\centering
\includegraphics{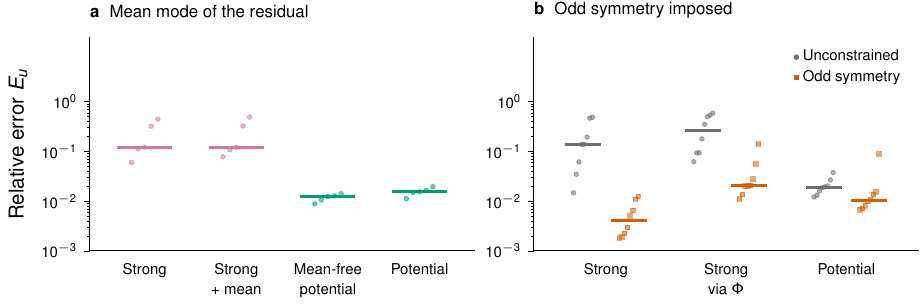}
\caption{Relative error $E_u$ for $\nu=0.01/\pi$. (a) Functionals in Eq.~\eqref{eq:fatorial} in order of appearance, with five paired seeds. (b) Methods (a), (c) and (d), with eight paired seeds. Circles and squares indicate the absence and enforcement of odd symmetry, respectively. Horizontal segments represent medians.}\label{fig:ctrl}
\end{figure}

Comparing methods (b), (c) and (d) distinguishes mass penalization from conservation by construction. Method (c) conserves mass by construction and method (b) penalizes it. In both, the median displacement with fixed points exceeds that of (d) by more than an order of magnitude (Table~\ref{tab:main}).

The potential loss also penalizes the mean mode of the residual, absent from the strong loss. Penalizing the mean mode keeps the median error with the strong loss at $12\%$. With the potential loss, removing this mode reduces the median from $1.6\%$ to $1.2\%$ (Figure~\ref{fig:ctrl}a). Median displacements are below $4\times10^{-4}$ with the potential loss and above $6\times10^{-3}$ with the strong loss under both conditions.

Since the solution is odd, the zero at the origin can be enforced by construction. Enforcing odd symmetry reduces the median error from $14\%$ to $0.40\%$ in (a), from $27\%$ to $2.1\%$ in (c) and from $1.9\%$ to $1.0\%$ in (d) (Figure~\ref{fig:ctrl}b).

\section{Discussion}\label{sec:disc}

In the direct parameterization, the results at the higher viscosity point to undersampling of the strong residual as one of the main causes of the observed displacement. The dependence of error on collocation points and the simultaneous reduction in displacement and quadrature discrepancy support this interpretation, and resetting L-BFGS memory alone does not reproduce the error reduction obtained with resampling. The reduction in quadrature discrepancy as the number of fixed points increases is consistent with Proposition~\ref{prop:amostra}. The estimate concerns the energy of a prescribed profile, whereas the transition observed in Figure~\ref{fig:pontos} characterizes the error of networks trained in the configurations considered. Concentration of the energy of the potential residual in low modes is consistent with the spectral bias of fully connected networks~\cite{rahaman2019}.

Mass penalization reduces median displacement, but exact conservation by construction coexists with large errors. The advantage of the potential loss persists after removal of the mean mode of the residual. At the higher viscosity, position errors occur even when the median width is close to the reference width.

In the potential parameterization, the large global error with the strong loss persists even when the quadratures agree. Quadrature discrepancy is therefore insufficient to explain the difference in accuracy between the two losses. In the run in Figure~\ref{fig:mapas}, method (d) combines the largest pointwise maximum of the strong residual with a small shock displacement. By Eq.~\eqref{eq:calibre}, the potential loss assigns less weight to high-frequency components of the strong residual. At the higher viscosity, method (a) has lower median global error than (d) with resampled points, with odd symmetry enforced and on the two largest sets of fixed points in Figure~\ref{fig:pontos}. At the lower viscosity, for comparable local densities, the reduction in $Na$ is consistent with greater variability of the sampled energy of the strong residual, and with resampled points method (d) has the lowest median error among the methods compared.

The preference between losses also depends on the problem considered. In operator learning experiments for Euler Riemann problems, Xiong and Liu~\cite{xiong2026} observe severe overshoots in some runs using only the attenuated potential residual.

\section{Concluding Remarks}\label{sec:concl}

In the viscous Burgers equation, shock location under direct parameterization is sensitive to sampling of the strong residual. In the displaced shock model, narrowing the layer increases the relative variance of the energy estimate for the strong residual, whereas the corresponding estimate for the potential residual retains bounded relative variance. For profiles with fixed center, the energy of the potential residual increases monotonically as the width increases beyond the exact width, whereas that of the strong residual decreases beyond three times that width.

The experiments support this interpretation. Resampling reduces displacement at both viscosities studied, with a more pronounced gain at the higher viscosity, and restarting the optimizer alone does not reproduce this gain. At the higher viscosity, the median global error of method (d) stabilizes with fewer fixed points. On the two largest sets evaluated, method (a) has lower median global error, and the median displacements of the two methods become close on the largest set. Under the same potential parameterization, the potential loss produces lower median displacement with fixed points at both viscosities. At the lower viscosity, its advantage in global error persists after resampling. At the higher viscosity, the advantage in location persists when the mean mode of the potential residual is removed, and enforcing odd symmetry fixes a zero at the origin.

Resampling and spatial integration of the residual act on distinct aspects of the approximation. The former refreshes the quadrature during training. The latter changes the spectral weighting of the strong residual, whose $\dot H^{-1}$ norm coincides on the periodic domain with the $L^2$ norm of the zero-mean potential residual. The relative advantage of the two strategies depends on viscosity and the number of collocation points.

\bibliographystyle{ieeetr}
\bibliography{references}

\end{document}